\documentclass[11pt,reqno]{amsart}
\usepackage{amsmath,amssymb}
\usepackage[letterpaper,margin=1in]{geometry}
\usepackage[hidelinks]{hyperref}
\hypersetup{unicode=true,
            pdftitle={On minima of conducting Riesz drops in higher dimensions},
            pdfauthor={Senping Luo and Boyi Shi}}
\newtheorem{theorem}{Theorem}[section]
\newtheorem{proposition}[theorem]{Proposition}
\newtheorem{lemma}[theorem]{Lemma}
\newtheorem{corollary}[theorem]{Corollary}
\theoremstyle{remark}

\numberwithin{equation}{section}
\newcommand{\R}{\mathbb R}
\newcommand{\cH}{\mathcal H}
\DeclareMathOperator{\Capa}{Cap}
\DeclareMathOperator{\diam}{diam}
\DeclareMathOperator{\dist}{dist}
\title[On minima of conducting Riesz drops]
      {On minima of conducting Riesz drops\\ in higher dimensions}
\author{Senping Luo}
\address[S.~Luo]{School of Mathematics and statistics, Jiangxi Normal University, Nanchang, 330022, China}
\email[S.~Luo]{luosp1989@163.com}

\author{Boyi Shi}
\address[B.~Shi]{School of Mathematics and statistics, Jiangxi Normal University, Nanchang, 330022, China}
\email[B.~Shi]{sby1121656811@163.com}

\date{}
\begin{document}
\begin{abstract}
We determine the infimum of $P(E)+\alpha I_{d-1}(E)$ among conducting
drops of fixed volume $|E|=|B_R|$ in $\mathbb{R}^d$, $d\geq 3$, where
$I_{d-1}(E)$ is the equilibrium energy of a unit charge for the Riesz
kernel $|x-y|^{1-d}$. For
$0<\alpha\leq\alpha_0=2\omega_{d-1}R^{2d-2}$, the ball $B_R$ is the
unique minimizer up to translation and sets of measure zero. For
$\alpha>\alpha_0$, the infimum equals
$d\omega_d\sqrt{2\alpha/\omega_{d-1}}$ and is unattained. Here
$\omega_j$ denotes the volume of the unit ball in $\mathbb{R}^j$.
We obtain the threshold from a sharp lower bound for
$P(E)I_{d-1}(E)$, with equality precisely for balls up to sets of
measure zero. In $d\geq 3$, we recover the same supercritical infimum
among smooth connected drops by joining separating balls with thin
tubes. In $d=2$, we prove that for $\alpha>4|B_R|/\pi$ the infimum
over smooth connected drops strictly exceeds the unrestricted value
$2\pi\sqrt{\alpha}$ found by Muratov, Novaga, and Ruffini \cite[Theorem~2.5, equation~(2.11)]{MNR}.
\end{abstract}
\maketitle

\section{Introduction}

For $d\geq2$ and $0<s<d$, we consider a compact conductor
$E\subset\R^d$, $|E|>0$, carrying one unit of charge. We define
\begin{equation}\label{eq:definition}
 I_s(E)=\min_{\mu(E)=1}
     \iint_{E\times E}\frac{d\mu(x)\,d\mu(y)}{|x-y|^s},
 \qquad
 \mathcal F_{\alpha,s}(E)=P(E)+\alpha I_s(E).
\end{equation}
We minimize over positive Borel measures of mass one on $E$. We take
$P(E)=|D\mathbf1_E|(\R^d)$ and $\alpha$ proportional to the squared charge.
Testing with $|E|^{-1}\mathbf1_E\,dx$ gives $I_s(E)<\infty$.
By weak compactness and lower semicontinuity, we obtain an equilibrium measure.

We write $B_R$ for the closed ball of radius $R$, $\omega_j$ for the volume of the unit ball in $\R^j$, and $m=|B_R|=\omega_dR^d$.
For $d\geq2$, $0<s<d-1$, and $\alpha>0$, Goldman, Novaga, and Ruffini
\cite[Theorem~1.1]{GNR1} proved that $\inf_{|E|=m}\mathcal F_{\alpha,s}(E)=P(B_R)$
and that the infimum is unattained. For $d\geq2$ and $d-1\leq s<d$, they proved
that the ball uniquely minimizes $\mathcal F_{\alpha,s}$ up to translation
and null sets for sufficiently small $\alpha>0$ among compact sets with
$P(E)=\cH^{d-1}(\partial E)<\infty$ \cite[Theorem~1.1]{GNR2}.
Their Riesz order and squared charge are $d-s$ and $\alpha$, respectively.

For $(d,s)=(2,1)$, Muratov, Novaga, and Ruffini
\cite[Corollary~2.3 and Theorems~2.4--2.5]{MNR} obtained the exact
threshold $\alpha_0=4m/\pi$. The disk is the unique minimizer up to translation
for $0<\alpha\leq4m/\pi$. For $\alpha>4m/\pi$, the infimum
$2\pi\sqrt{\alpha}$ is unattained. Their surface term is
$\cH^1(\partial E)$. For the De Giorgi perimeter, their Corollary~2.3 gives $P(E)I_1(E)\geq\pi^2$,
with equality only for disks up to translation and null sets. Their
construction with separating disks thus gives the same classification for
$P(E)+\alpha I_1(E)$. Since the disk is smooth and connected, it remains
the unique minimizer in this class at and below the threshold.

For $d\geq2$, $d-1\leq s<d$, and $(d,s)\ne(2,1)$, Muratov, Novaga,
and Ruffini \cite[pp.~1774--1775]{MNR22} discussed the existence of minimizers
in the absence of an external potential. In Theorem~\ref{thm:phase}, we
settle the endpoint case $s=d-1$ for $d\geq3$ and every $\alpha>0$. For $(d,s)=(2,1)$, they
identified the $L^1$ relaxation in a confining potential
\cite[Theorem~1]{MNR22}. Ruffini \cite[Section~2.1]{Ruffini} discusses the
conducting-drop problem in $\R^d$, $d\geq2$.

For $d\geq2$, $d-1<s<d$, and $\alpha>0$, Goldman, Novaga, and Ruffini
\cite[Definition~2.2 and Theorem~3.11]{GNR2} proved the existence of a
generalized minimizer, in which charge may split among components at
infinite separation. For $d=2$ and $1\leq s<2$, they proved nonexistence of
ordinary minimizers for sufficiently large charge \cite[Theorem~1.6]{GNR2}.

We consider $s=d-1$, for which $|x-y|^{1-d}$ is the Newtonian kernel
in $\R^{d+1}$ restricted to $\R^d\times\{0\}$. By scaling,
\[
 \frac{1}{I_s(B_r)}=\frac{r^s}{I_s(B_1)},\qquad
 P(B_r)=r^{d-1}P(B_1).
\]
Hence $I_s(B_r)^{-1}/P(B_r)$ is independent of $r$ exactly when
$s=d-1$. We write $\Capa(E)=I_{d-1}(E)^{-1}$ and
$\mathcal F_\alpha(E)=P(E)+\alpha I_{d-1}(E)$ for $\alpha\in\R$.
At fixed volume $m=\omega_dR^d>0$, we set
\[
 \begin{aligned}
 \mathcal A_m
   &=\{E\subset\R^d:E\text{ compact},\ |E|=m,\
             P(E)<\infty,\ \cH^{d-1}(\partial E)<\infty\},\\
 \mathcal A_m^{\rm conn}
   &=\{\overline G:G\subset\R^d\text{ bounded, open and connected},\
             \partial G\text{ of class } C^\infty,\ |G|=m\}.
 \end{aligned}
\]
For $E\in\mathcal A_m$, we take $\overline{\operatorname{int}E}$ as
its representative. This choice preserves volume, perimeter, and capacity
(Proposition~\ref{prop:product}) and leaves every member of
$\mathcal A_m^{\rm conn}$ unchanged.

\begin{theorem}[Minima of conducting drops]\label{thm:phase}
Let $d\geq3$, $m>0$, $R=(m/\omega_d)^{1/d}$, and define
\begin{equation}\label{eq:constants}
 \alpha_0:=2\omega_{d-1}R^{2d-2}
          =2\omega_{d-1}\left(\frac{m}{\omega_d}\right)^{2(d-1)/d}.
\end{equation}
For $\alpha>0$, the following hold.
\begin{enumerate}
 \item[\textup{(i)}] If $\alpha\leq\alpha_0$, the closed ball $B_R$ is the unique
 minimizer, up to translation, of $P(E)+\alpha I_{d-1}(E)$ in each of
 the classes $\mathcal A_m$ and $\mathcal A_m^{\rm conn}$.
 \item[\textup{(ii)}] If $\alpha>\alpha_0$, the two classes have the same
 infimum for $P(E)+\alpha I_{d-1}(E)$, and neither class admits a minimizer.
\end{enumerate}
Furthermore, for every $\alpha\in\R$ we have
\begin{equation}\label{eq:result}
 \begin{aligned}
 \inf_{E\in\mathcal A_m^{\rm conn}}\bigl(P(E)+\alpha I_{d-1}(E)\bigr)
 &=\inf_{E\in\mathcal A_m}\bigl(P(E)+\alpha I_{d-1}(E)\bigr)\\[3pt]
 &=d\omega_d
 \begin{cases}
 \displaystyle R^{d-1}+\frac{\alpha}{2\omega_{d-1}R^{d-1}},
       & \alpha\leq\alpha_0,\\[6pt]
 \displaystyle\sqrt{\frac{2\alpha}{\omega_{d-1}}},
       & \alpha>\alpha_0 .
 \end{cases}
 \end{aligned}
\end{equation}
If $\alpha>\alpha_0$, the least number of balls in a minimizing sequence
in $\mathcal A_m$ formed by mutually separating balls of fixed positive
radii is $\lceil(\alpha/\alpha_0)^{d/2}\rceil$.
\end{theorem}

For $\alpha\leq\alpha_0$, minimality in the connected class follows from
$B_R\in\mathcal A_m^{\rm conn}\subset\mathcal A_m$.
Uniqueness in both classes extends to $\alpha\leq0$.
For $\alpha>\alpha_0$ and $d\geq3$, we join the balls by tubes of
length $L$ and radius $t$. We choose $L\to\infty$ and $t\downarrow0$
with lateral surface measure $(d-1)\omega_{d-1}Lt^{d-2}\to0$.
After smoothing and rescaling, we obtain smooth connected drops whose
energies converge to the unrestricted infimum. A connected drop attaining
this value would also minimize in $\mathcal A_m$. In the plane,
the lateral boundary has length $2L$. In Section~\ref{sec:connected},
we use $2\diam(G)\leq P(G)$ and the equality case of the perimeter--capacity
inequality to prove the strict gap in Proposition~\ref{prop:planar-gap}
for $\alpha>4m/\pi$. We leave open whether a smooth connected planar
drop attains the larger infimum.

For $d=3$, $R=1$, $m=4\pi/3$, and kernel $|x-y|^{-2}$, we obtain
\[
 \alpha_0=2\pi,\qquad
 \inf\mathcal F_\alpha=
 \begin{cases}
 4\pi+2\alpha,&\alpha\leq 2\pi,\\
 4\sqrt{2\pi\alpha},&\alpha>2\pi .
 \end{cases}
\]
The least number of separating balls of fixed positive radii is two for
$2\pi<\alpha\leq2^{2/3}(2\pi)$. For such a pair, $r_1\ne r_2$ in the
interior and $r_1=r_2$ at the upper endpoint.

For $d\geq3$ and $d-1<s<d$, we take two balls of radius
$r=2^{-1/d}R$ centered at $0$ and $z\in\R^d$. The interaction tends to zero
as $|z|\to\infty$, and $\min_{0\leq t\leq1}\{t^2+(1-t)^2\}=1/2$. Thus
\[
 \lim_{|z|\to\infty}\mathcal F_{\alpha,s}\bigl(B_r\cup(z+B_r)\bigr)
 =2^{1/d}P(B_R)+\alpha\,2^{s/d-1}I_s(B_R).
\]
We therefore have $\inf\mathcal F_{\alpha,s}<\mathcal F_{\alpha,s}(B_R)$
whenever
\[
 \alpha>
 \frac{2^{1/d}-1}{1-2^{s/d-1}}\,\frac{P(B_R)}{I_s(B_R)}.
\]
For $d\geq3$ and $d-1<s<d$, we know of no classification
of ordinary minimizers valid for all charges. Even for $d=3$ and $2<s<3$,
it remains open whether a nonspherical drop minimizes after the ball
loses optimality or whether nonattainment begins at that threshold.

For $(d,s)=(3,1)$, Rayleigh \cite{Rayleigh} studied the linear
instability of the sphere, and Muratov and Novaga \cite{MN} found smooth
perturbations that lower the energy for every $\alpha>0$.
Goldman and Ruffini \cite[Section~2]{GR} review the dependence on the admissible class in $d\geq2$, including the Coulomb case $(d,s)=(3,1)$. For discrete charges with solvation spheres in $d=3$,
Muratov, Novaga, and Zaleski \cite[Theorems~3.3--3.5]{MNZ} obtained an
asymptotically sharp existence threshold for the number of charges in
a large drop. The first author and Wei determined the critical
volume for disk minimality in the Gamow model with uniform charge in
$d=2$~\cite{LWGamow} and for ball minimality in the Riesz and Yukawa
atomic models in $d\geq2$~\cite[Theorem~1.1]{LWAtomic}. For the Riesz
atom, this critical volume vanishes when $d-1\leq s<d$.

For $d\geq2$, $0<s<d$, and $\alpha>0$, Goldman, Novaga, and Ruffini
\cite[Theorem~2.3]{GNRconv} proved the existence of a minimizer among
convex sets of fixed volume. For $d=2$, Dayrens, Masnou, Novaga, and Pozzetta
\cite[Theorem~4.1]{DMNP} proved that the relaxed connected perimeter of
an essentially bounded set of finite perimeter with
$\cH^1(\partial E\mathbin{\triangle}\partial^*E)=0$
equals $P(E)$ plus twice the length of a shortest Steiner connection.

In Section~\ref{sec:perimeter}, we prove the sharp lower bound for
$P(E)I_{d-1}(E)$ and characterize the case of equality.
In Section~\ref{sec:connected}, we prove Theorem~\ref{thm:phase} for
$d\geq3$ and establish the strict energy gap for smooth connected drops
in $d=2$. In Section~\ref{sec:diagram}, we compute the leading interaction
between distant conductors and determine the perimeter--capacity diagram
at fixed volume.

\section{A sharp perimeter--capacity inequality}\label{sec:perimeter}

For $d\geq2$, we use normalized surface measure $du$ on $S^{d-1}$.
We write $\pi_u:\R^d\to u^\perp$ for orthogonal projection and denote
Lebesgue measure on $u^\perp$ by $|\,\cdot\,|_{d-1}$.
We apply Mattila's mean projection bound for $k$-planes in $\R^d$,
$1\leq k<d$, with $k=d-1$
\cite[Theorem~3.2]{Mattila90}, \cite[Corollary~9.10 and Remark~9.11]{Mattila95}.
We combine this estimate with his perimeter bound for hyperplane projections
in $\R^d$ \cite[Section~2]{Mattila04} and characterize the cases of equality.
For $d\geq2$ and $s=d-1$, the equilibrium density on a ball follows
from Riesz's formula \cite[Section~16, formula~(1)]{Riesz}, with
the normalization in Landkof \cite[pp.~163--164]{Landkof} and
Chafa\"i, Saff, and Womersley \cite[Theorem~1.1]{CSW}.

\begin{proposition}\label{prop:product}
Let $d\geq2$ and let $E\subset\R^d$ be compact, with $|E|>0$ and
$\cH^{d-1}(\partial E)<\infty$. Then
\begin{equation}\label{eq:product}
                 P(E)I_{d-1}(E)\ \geq\
                 \frac{(d\omega_d)^2}{2\omega_{d-1}}.
\end{equation}
Equality holds exactly when $E$ agrees almost everywhere with a ball.
For the closed ball of radius $r$ centered at the origin, an equilibrium
charge has density
\begin{equation}\label{eq:charge-density}
 g_r(x)=
 \frac{1}{\pi\omega_{d-1}r^{d-1}\sqrt{r^2-|x|^2}}
 \quad (|x|<r),\qquad g_r(x)=0\quad (|x|\geq r).
\end{equation}
\end{proposition}

\begin{proof}
For a finite positive measure $\mu$, we set
$\mathcal I(\mu)=\iint |x-y|^{1-d}\,d\mu(x)\,d\mu(y)$.
For a measure $\nu$ on a hyperplane, we write $\|\nu\|_2=\|g\|_2$
if $d\nu=g\,dy$ with $g\in L^2$, and $\|\nu\|_2=+\infty$ otherwise.
For compactly supported $\mu$, we first prove the identity
\begin{equation}\label{eq:projection-energy}
 \int_{S^{d-1}}\|(\pi_u)_\#\mu\|_2^2\,du
                    =\frac{2}{d\omega_d}\mathcal I(\mu).
\end{equation}
For $\mu=f\,dx$, $0\leq f\in\mathcal S(\R^d)$, we obtain \eqref{eq:projection-energy} from Fubini's theorem and the polar-coordinate identity
\begin{align*}
 \int_{S^{d-1}}\|(\pi_u)_\#\mu\|_2^2\,du
 &=\int_{S^{d-1}}\int_{\R^d}f(x)\int_{\R}f(x+tu)\,dt\,dx\,du\\
 &=\frac2{d\omega_d}\iint_{\R^d\times\R^d}
       \frac{f(x)f(y)}{|x-y|^{d-1}}\,dy\,dx .
\end{align*}
For general $\mu$, we convolve with the heat kernel $h_t$ on $\R^d$.
Since its projection is the heat kernel on $u^\perp$, Plancherel's theorem and monotone convergence give
\[
 \|(\pi_u)_\#(\mu*h_t)\|_2^2\uparrow\|(\pi_u)_\#\mu\|_2^2
 \quad(t\downarrow0),
\]
including the limit $+\infty$. For $k(z)=|z|^{1-d}$ we have
\begin{gather*}
 \mathcal I(\mu*h_t)=\iint(k*h_{2t})(x-y)\,d\mu(x)\,d\mu(y),\\
 (k*h_{2t})(z)\longrightarrow k(z),\qquad k(0)=+\infty,\qquad
 (k*h_{2t})(z)\leq C_d|z|^{1-d}\quad(z\neq0).
\end{gather*}
By scaling, it suffices to prove the bound for $t=1$. The convolution is bounded for $|z|\leq1$.
For $|z|\geq1$, we split the integral at $|z-y|=|z|/2$ and use
$h_2(y)\leq C_d\exp(-|z|^2/32)$ on $|z-y|<|z|/2$.
We obtain \eqref{eq:projection-energy} by dominated convergence when $\mathcal I(\mu)<\infty$
and by Fatou's lemma when $\mathcal I(\mu)=\infty$.

Testing \eqref{eq:definition} with $|E|^{-1}\mathbf1_E\,dx$, we find
\[
 I_{d-1}(E)\leq\frac{1}{|E|^2}\iint_{E\times E}\frac{dx\,dy}{|x-y|^{d-1}}<\infty .
\]
If $\mathcal I(\mu)<\infty$, then for $\mu$-almost every $x$,
\[
 \int_0^1\frac{\mu(B_t(x))}{t^d}\,dt<\infty,\qquad
 \frac{\mu(B_r(x))}{r^{d-1}}\leq\frac{d-1}{1-2^{1-d}}
 \int_r^{2r}\frac{\mu(B_t(x))}{t^d}\,dt\longrightarrow0 .
\]
For a Borel set $A$ with $\cH^{d-1}(A)<\infty$ and $\varepsilon>0$, we cover the set on the left
by balls centered in it. The definition of Hausdorff measure then gives
\[
 \mu\bigl(\{x\in A:\mu(B_r(x))\leq\varepsilon r^{d-1}\ \text{for all }0<r<1/j\}\bigr)
 \leq C_d\varepsilon\cH^{d-1}(A).
\]
Letting $j\to\infty$ and $\varepsilon\downarrow0$, we obtain $\mu(A)=0$.
With $\Omega=\operatorname{int}E$, we have $E\setminus\Omega\subset\partial E$
and $\cH^{d-1}(\partial E)<\infty$. It follows that $|E\setminus\Omega|=0$ and that every
finite-energy probability measure on $E$ assigns full mass to $\Omega$.
We may therefore replace $E$ by $\overline\Omega$ without changing its volume,
perimeter, or finite-energy probability measures.

Since $\Omega$ contains a ball, $|\pi_u\Omega|_{d-1}>0$ for every $u\in S^{d-1}$.
As $\cH^{d-1}(\partial E)<\infty$, we have $P(E)<\infty$.
Every line meeting $\Omega$ contains an interval in $\Omega$, so on almost every
such line the slice of $\mathbf1_E$ has variation at least two.
By slicing $E\subset\R^d$ along lines parallel to $u$ \cite[Chapter~18]{Maggi}, we obtain
\[
 2|\pi_u\Omega|_{d-1}\leq |D_u\mathbf1_E|(\R^d)
      =\int_{\partial^*E}|u\cdot\nu_E|\,d\cH^{d-1}.
\]
Averaging in $u$ and using
$\int_{S^{d-1}}|u\cdot v|\,du=2\omega_{d-1}/(d\omega_d)$ for $|v|=1$, we obtain
\begin{equation}\label{eq:mean-shadow}
       \int_{S^{d-1}} |\pi_u\Omega|_{d-1}\,du \leq
                    \frac{\omega_{d-1}}{d\omega_d}P(E).
\end{equation}
For the equilibrium measure $\mu$ we have $((\pi_u)_\#\mu)(\pi_u\Omega)=1$.
We apply Cauchy--Schwarz on $u^\perp$ and then Jensen's inequality on $S^{d-1}$ to obtain
\begin{equation}\label{eq:projection-chain}
 \frac{2}{d\omega_d}I_{d-1}(E)
 \geq \int_{S^{d-1}}\frac{du}{|\pi_u\Omega|_{d-1}}
 \geq \frac{1}{\int_{S^{d-1}}|\pi_u\Omega|_{d-1}\,du}
 \geq \frac{d\omega_d}{\omega_{d-1}P(E)} .
\end{equation}
For $g_r$ in \eqref{eq:charge-density} we use the line integral
\[
 \int_{-\sqrt{r^2-\rho^2}}^{\sqrt{r^2-\rho^2}}
       \frac{dt}{\sqrt{r^2-\rho^2-t^2}}=\pi \quad(0\leq\rho<r)
\]
to obtain
\[
 (\pi_u)_\#(g_r\,dx)=\frac{\mathbf1_{\pi_u B_r}}{\omega_{d-1}r^{d-1}}\,dy,
 \qquad \int_{\R^d}g_r\,dx=1.
\]
Thus $g_r\,dx$ gives equality at each step, and
$I_{d-1}(B_r)=d\omega_d/(2\omega_{d-1}r^{d-1})$.

We now assume equality. If $\overline\Omega$ is nonconvex, we choose
$x,z\in\Omega$ and $y\in(x,z)\setminus\overline\Omega$. We choose disjoint balls centered at $x,y,z$, with the outer two in $\Omega$
and the middle one outside $\overline\Omega$. In each direction in an open set,
a family of lines of positive measure meets the three balls in this order.
On almost every such line the variation is at least four, so
\eqref{eq:mean-shadow} is strict. Hence $\overline\Omega$ is convex, and
$\Omega\subset\overline\Omega\subset E$ gives $\Omega=\operatorname{int}\overline\Omega$.
Since $|\partial(\pi_u\overline\Omega)|_{d-1}=0$, equality in
\eqref{eq:mean-shadow} and \eqref{eq:projection-chain} yields, for almost every $u$,
\[
 |\pi_u\Omega|_{d-1}=\frac{\omega_{d-1}P(E)}{d\omega_d},\qquad
 (\pi_u)_\#\mu=\frac{d\omega_d}{\omega_{d-1}P(E)}
                      \mathbf1_{\pi_u\overline\Omega}\,dy .
\]
By Lemma~\ref{lem:rigidity}, $\overline\Omega$ is a ball. Conversely, if $E$ agrees almost everywhere
with a ball $B$, compactness gives $\overline B\subset E$ and $E\setminus\overline B\subset\partial E$.
The boundary $\partial E$ carries no finite-energy charge. Equality almost everywhere
gives $P(E)=P(B)$, and the absence of charge on the excess boundary gives
$I_{d-1}(E)=I_{d-1}(\overline B)$.
\end{proof}

For $d\geq2$, Ilmavirta and Paternain \cite[Theorem~2]{IP} proved that a
smooth bounded strictly convex domain admitting an $L^1$ function with
constant nonzero X-ray transform is a ball. Dutta and Sahoo \cite{DS}
treated bounded planar domains and, for $d\geq3$, bounded convex domains.
For $d\geq2$ and the kernel $|x-y|^{1-d}$, Wallin \cite{Wallin} proved that the equilibrium measure is absolutely continuous in the interior, and
Dunkels \cite[Theorem~2]{Dunkels} gave an analytic density formula.
For the sets considered here, the boundary is polar. We prove rigidity from the projections of the measure.

\begin{lemma}\label{lem:rigidity}
Let $K\subset\R^d$, $d\geq2$, be a convex body and let $\mu$ be a
finite positive Borel measure supported on $K$. Suppose that some $c>0$
satisfies
\[
 (\pi_u)_\#\mu=c\,{\bf1}_{\pi_u K}\,d\mathcal H^{d-1}
 \qquad\text{for almost every }u\in S^{d-1}.
\]
Then $K$ is a ball.
\end{lemma}

\begin{proof}
For each $u$, we choose directions $u_j\to u$ for which the identity holds and rotations
$A_j\to\mathrm{Id}$ with $A_ju=u_j$. On $u^\perp$ we have
\[
 (A_j^{-1})_\#(\pi_{u_j})_\#\mu\rightharpoonup(\pi_u)_\#\mu,\qquad
 \pi_u(A_j^{-1}K)\longrightarrow\pi_u K\quad\text{in Hausdorff distance}.
\]
Since $\partial(\pi_u K)$ has zero $(d-1)$-dimensional measure, the indicators of the projections converge almost everywhere. Thus the identity holds for every $u$.

We apply the planar moment argument of Ilmavirta and Paternain \cite[Section~3]{IP} to the sections of the convex body. We fix a two-dimensional subspace $W$, write
$K_z=\{w\in W:z+w\in K\}$ for $z\in W^\perp$, and choose $z_0$ with
$(z_0+W)\cap\operatorname{int}K\neq\varnothing$. For $K_z\neq\varnothing$
and orthonormal $u,v\in W$ we have
\[
 z+tv\in\pi_u K\quad\Longleftrightarrow\quad
 a_v(z):=\min_{w\in K_z}v\cdot w\ \leq\ t\ \leq \max_{w\in K_z}v\cdot w=:b_v(z).
\]
On the projection of $K$ onto $W^\perp$, $a_v$ is convex and $b_v$ is concave. Both are therefore continuous at the interior point $z_0$.

We take $D_\varepsilon=\{z\in W^\perp:|z-z_0|<\varepsilon\}$. For sufficiently small $\varepsilon>0$, we
integrate $1$ and $v\cdot x$ against the projected measure to obtain
\begin{align*}
 \mu(D_\varepsilon+W)&=c\int_{D_\varepsilon}(b_v-a_v)\,dz,\\
 \int_{D_\varepsilon+W}v\cdot x\,d\mu(x)&=\frac{c}{2}\int_{D_\varepsilon}(b_v^2-a_v^2)\,dz .
\end{align*}
For $d=2$ we use the convention $|D_\varepsilon|=1$. Continuity at $z_0$ gives
\begin{align*}
 b_v(z_0)-a_v(z_0)&=\lim_{\varepsilon\downarrow0}
       \frac{\mu(D_\varepsilon+W)}{c|D_\varepsilon|}=:\ell>0,\\
 \frac{a_v(z_0)+b_v(z_0)}2&=\lim_{\varepsilon\downarrow0}
 \frac{\int_{D_\varepsilon+W} v\cdot x\,d\mu(x)}{\mu(D_\varepsilon+W)} .
\end{align*}
The first limit is independent of $v$. We evaluate the second limit for each vector of an orthonormal basis of $W$. By linearity there is $q\in W$ such that
\[
 b_v(z_0)=v\cdot q+\ell/2\quad(v\in W,\ |v|=1),\qquad
 K_{z_0}=\{w\in W:|w-q|\leq\ell/2\}.
\]

For $d=2$, the preceding identity gives the disk. For $d\geq3$, we use the diameter argument of Dutta and Sahoo \cite{DS}.
We choose a diameter $[a,b]$ of $K$ and translate its midpoint to $0$, so $b=-a$.
If $0\in\partial K$, a supporting hyperplane at $0$ contains $[-a,a]$.
We take the plane through $a,-a$ and an interior point off the supporting hyperplane. It cuts $K$
in a disk with diameter $[-a,a]$. The disk crosses the supporting hyperplane,
a contradiction. Hence $0\in\operatorname{int}K$. Each plane through
$[-a,a]$ therefore cuts $K$ in the disk with this diameter. Taking the union of these disks, we obtain
$K=B_{|a|}$.
\end{proof}

\section{The charge threshold and the planar energy gap}\label{sec:connected}

We extend the two-component estimate of Muratov, Novaga, and Ruffini
for $d=2$ \cite[Lemma~3.2]{MNR} to $N$ components in $\R^d$, $d\geq2$.

\begin{lemma}\label{lem:separated}
Let $K_1,\ldots,K_N\subset\R^d$ be compact, $c_i=\Capa(K_i)>0$,
$S=\sum_i c_i$, and $\dist(K_i,K_j)\geq D>0$ for $i\ne j$. Then
\begin{equation}\label{eq:separation-estimate}
  0\leq I_{d-1}\Bigl(\bigcup_{i=1}^N K_i\Bigr)-\frac1S
  \leq \frac{1}{D^{d-1}}
       \left(1-\sum_{i=1}^N\frac{c_i^2}{S^2}\right).
\end{equation}
The left inequality is strict for $N\geq2$. Under translations of
fixed sets with $D\to\infty$, the equilibrium charge on $K_i$
converges to $c_i/S$.
\end{lemma}

\begin{proof}
For a finite-energy probability measure $\mu$ on $\bigcup_i K_i$
we set $w_i=\mu(K_i)$. Dropping the nonnegative mutual interactions and using
$\sum_iw_i=1$, we obtain
\begin{equation}\label{eq:charge-squares}
 \iint\frac{d\mu(x)\,d\mu(y)}{|x-y|^{d-1}}
 \geq\sum_i\frac{w_i^2}{c_i}
 =\frac1S+\sum_i\frac{(w_i-c_i/S)^2}{c_i}.
\end{equation}
If the energy equals $1/S$, then $w_i=c_i/S>0$ for every $i$.
For $N\geq2$ these charges give a strictly positive mutual interaction.
For the upper bound we take $\mu=\sum_i(c_i/S)\mu_i$, where $\mu_i$
is the equilibrium probability measure on $K_i$. Since
$|x-y|^{1-d}\leq D^{1-d}$ on $K_i\times K_j$ for $i\ne j$,
we bound the mutual interaction by
$D^{1-d}\sum_{i\ne j}c_ic_j/S^2$ and obtain
\eqref{eq:separation-estimate}. For the equilibrium charges $w_i$,
\eqref{eq:charge-squares} then gives
\[
 0\leq\sum_i\frac{(w_i-c_i/S)^2}{c_i}
 \leq D^{1-d}\left(1-\sum_i\frac{c_i^2}{S^2}\right)
 \longrightarrow0.
\]
\end{proof}

For finitely many balls of fixed radii with pairwise distances at
least $L$, Lemma~\ref{lem:separated} gives
\[
 P\Bigl(\bigcup_i B_{r_i}(x_i)\Bigr)=\sum_iP(B_{r_i}),\qquad
 \Capa\Bigl(\bigcup_i B_{r_i}(x_i)\Bigr)\longrightarrow
              \sum_i\Capa(B_{r_i})\quad(L\to\infty).
\]
By separating the balls we approach equality in Proposition~\ref{prop:product}
at each prescribed perimeter $p\geq P(B_R)$ and volume $m=\omega_dR^d$.

\begin{proof}[Proof of Theorem~\ref{thm:phase}]
We write $p=P(E)\geq P(B_R)$. For $d\geq3$ and $|E|=|B_R|$, the
isocapacitary inequality gives $\Capa(E)\geq\Capa(B_R)$ \cite{Mendez}.
For $\alpha<0$, we obtain
\[
 \mathcal F_\alpha(E)-\mathcal F_\alpha(B_R)
  =p-P(B_R)+|\alpha|\bigl(I_{d-1}(B_R)-I_{d-1}(E)\bigr)
  \geq p-P(B_R)\geq0.
\]
By isoperimetry and our choice of representative, equality implies
$E=B_R$ up to translation.

For $\alpha\geq0$, we deduce from \eqref{eq:product} and \eqref{eq:constants} that
\begin{equation}\label{eq:scalar-energy}
  \mathcal F_\alpha(E)\geq p+\frac{\alpha(d\omega_d)^2}{2\omega_{d-1}p}
   =p+\frac{\alpha}{\alpha_0}\frac{P(B_R)^2}{p}.
\end{equation}
For $0\leq\alpha\leq\alpha_0$, equality for the ball in
\eqref{eq:product} gives
\[
 \mathcal F_\alpha(E)-\mathcal F_\alpha(B_R)
 \geq\bigl(p-P(B_R)\bigr)
     \left(1-\frac{\alpha P(B_R)}{\alpha_0p}\right)
 \geq\frac{(p-P(B_R))^2}{p}.
\]
Equality therefore requires $p=P(B_R)$ even at $\alpha=\alpha_0$.

For $\alpha>\alpha_0$, we set
$p_*=d\omega_d\sqrt{\alpha/(2\omega_{d-1})}>P(B_R)$. We have
\begin{equation}\label{eq:supercritical-deficit}
  \mathcal F_\alpha(E)-2p_*
   =\frac{(p-p_*)^2}{p}
    +\frac{\alpha}{p}\left(pI_{d-1}(E)-\frac{(d\omega_d)^2}{2\omega_{d-1}}\right).
\end{equation}
A zero deficit would give both $p=p_*$ and equality in
\eqref{eq:product}, which forces $p=P(B_R)<p_*$.
Thus $\mathcal F_\alpha(E)>2p_*$.

As in the construction for $d=2$ by Muratov, Novaga, and Ruffini
\cite[formulas~(4.7)--(4.8)]{MNR}, we separate balls of fixed radii.
We take $N=\lceil(\alpha/\alpha_0)^{d/2}\rceil$ and choose
$u\in(0,1]$ such that
\[
  \frac{1+(N-1)u^{d-1}}{(1+(N-1)u^d)^{(d-1)/d}}
  =\sqrt{\frac{\alpha}{\alpha_0}}=\frac{p_*}{P(B_R)}.
\]
We obtain such a $u$ by continuity since the left-hand side takes the
values $1$ and $N^{1/d}$ at $u=0$ and $u=1$, respectively.
With $r_1=R(1+(N-1)u^d)^{-1/d}$ and $r_2=\cdots=r_N=ur_1$,
we obtain
\[
 \sum_i r_i^d=R^d,\qquad \sum_i P(B_{r_i})=p_*,
 \qquad \sum_i\Capa(B_{r_i})=\frac{2\omega_{d-1}p_*}{(d\omega_d)^2}
 =\frac{\alpha}{p_*}.
\]
By Lemma~\ref{lem:separated}, their union $E$ satisfies
$I_{d-1}(E)\to p_*/\alpha$ and $\mathcal F_\alpha(E)\to2p_*$
as the balls separate.

Conversely, consider a minimizing sequence of $k$ separating balls of
fixed positive radii $r_i$. Since their total perimeter is constant,
\eqref{eq:supercritical-deficit} gives $p=p_*$. By H\"older's
inequality we have
\[
 \sqrt{\frac{\alpha}{\alpha_0}}
 =\frac{p_*}{P(B_R)}
 =\frac{\sum_{i=1}^k r_i^{d-1}}
        {(\sum_{i=1}^k r_i^d)^{(d-1)/d}}
 \leq k^{1/d}.
\]
Hence $k\geq\lceil(\alpha/\alpha_0)^{d/2}\rceil$, and our construction
attains this bound.

We now consider smooth connected drops in $d\geq3$.
For $\alpha\leq\alpha_0$, the unrestricted result and
$B_R\in\mathcal A_m^{\rm conn}\subset\mathcal A_m$ give the same infimum
and the same minimizers in both classes. We now fix $\alpha>\alpha_0$.
We join successive centers of the disjoint balls in
$E=\bigcup_{i=1}^N B_{r_i}(x_i)$, $|E|=m$, and set
\[
 K=E\cup\bigcup_{i=1}^{N-1}[x_i,x_{i+1}],\qquad
 K_t=\{x\in\R^d:\dist(x,K)<t\}.
\]
By subadditivity of perimeter, we sum the surface areas of the
enlarged balls and the thickened segments to obtain
\[
 \begin{aligned}
 P(K_t)&\leq \sum_{i=1}^N P(B_{r_i+t})
  +(d-1)\omega_{d-1}t^{d-2}\sum_{i=1}^{N-1}|x_{i+1}-x_i|
  +(N-1)d\omega_dt^{d-1}\\
 &=P(E)+o(1)\qquad(t\downarrow0).
 \end{aligned}
\]
We choose a smooth nonnegative mollifier of integral one supported in $B_{t/4}$.
For $f_t=\mathbf1_{K_t}*\rho_{t/4}$ the support condition and the coarea formula give
\[
 f_t|_K=1,\qquad \operatorname{supp}f_t\subset K_{2t},\qquad
 \int_0^1 P(\{f_t>s\})\,ds
   =\int_{\R^d}|\nabla f_t|\,dx\leq P(K_t).
\]
We choose a regular value $s\in(0,1)$ with
$P(\{f_t>s\})\leq P(K_t)+t$. Since $K$ is connected, a single component
$G_t$ of $\{f_t>s\}$ contains $K$. Its boundary is smooth, and
\[
 \begin{aligned}
 &E\subset G_t\subset K_{2t},\qquad
   m\leq|G_t|\leq |K_{2t}|\longrightarrow |K|=m,\\
 &P(G_t)\leq P(K_t)+t,\qquad I_{d-1}(\overline G_t)\leq I_{d-1}(E).
 \end{aligned}
\]
Since $m/|G_t|\to1$ and $\alpha>0$, homogeneity gives
\[
 \left(\frac{m}{|G_t|}\right)^{1/d}\overline G_t\in\mathcal A_m^{\rm conn},
 \qquad
 \limsup_{t\downarrow0}\mathcal F_\alpha\!\left(
  \left(\frac{m}{|G_t|}\right)^{1/d}\overline G_t\right)
 \leq\mathcal F_\alpha(E).
\]
We apply this estimate along the minimizing sequence of separated balls
constructed above. A diagonal choice gives the same infimum in both classes,
since $\mathcal A_m^{\rm conn}\subset\mathcal A_m$.
Since the unrestricted infimum is unattained, the infimum over smooth
connected drops is also unattained.
\end{proof}

For $d=2$ and $\alpha>4m/\pi$, Muratov, Novaga, and Ruffini
\cite[Theorem~2.5]{MNR} obtained the unrestricted infimum $2\pi\sqrt\alpha$.
To prove the strict gap, we combine their planar convex-hull estimate \cite[Section~3]{MNR} with
rigidity at fixed perimeter. Alternatively, we may fill the holes
and apply their disk theorem for unconstrained area
\cite[Theorem~2.1]{MNR} together with their compactness argument for boundaries in $\R^2$
\cite[proof of Theorem~3, (5.34)--(5.36)]{MNR22}.

\begin{proposition}[Planar connected energy gap]\label{prop:planar-gap}
Let $d=2$, $m>0$, and $\alpha>4m/\pi$. Then
 \[
  \inf_{E\in\mathcal A_m^{\rm conn}}\mathcal F_\alpha(E)
    >\inf_{E\in\mathcal A_m}\mathcal F_\alpha(E)
    =2\pi\sqrt{\alpha}.
 \]
\end{proposition}

\begin{proof}
We fix $\alpha>4m/\pi$. Suppose there is a sequence of smooth bounded connected domains
$G_j\subset\R^2$ with $|G_j|=m$ and
$\mathcal F_\alpha(\overline G_j)\to2\pi\sqrt\alpha$. By \eqref{eq:product},
\[
 0\leq\frac{(P(G_j)-\pi\sqrt\alpha)^2}{P(G_j)}
 \leq\mathcal F_\alpha(\overline G_j)-2\pi\sqrt\alpha\longrightarrow0.
\]
Hence $P(G_j)\to\pi\sqrt\alpha$ and
$I_1(\overline G_j)\to\pi/\sqrt\alpha$.
We write $C_j$ for the closed convex hull of $G_j$ and $L_j$ for the
length of the outer Jordan curve of $G_j$.
From the planar Cauchy projection formula and monotonicity under inclusion we obtain
\[
 2\diam(G_j)\leq P(C_j)\leq L_j\leq P(G_j),\qquad
 I_1(C_j)\leq I_1(\overline G_j).
\]
By \eqref{eq:product}, $P(C_j)I_1(C_j)\geq\pi^2$. Thus
$P(C_j),L_j\to\pi\sqrt\alpha$ and $I_1(C_j)\to\pi/\sqrt\alpha$.
After translating and taking a subsequence, we have $C_j\to C$ in
Hausdorff distance. By continuity of area and perimeter for convex bodies,
$|C|\geq m$ and $P(C)=\pi\sqrt\alpha$. We take a weak limit of the equilibrium
measures and apply \eqref{eq:product} and lower semicontinuity to obtain
\[
 \frac{\pi^2}{P(C)}\leq I_1(C)\leq\liminf_j I_1(C_j)
      =\frac{\pi}{\sqrt\alpha}=\frac{\pi^2}{P(C)}.
\]
The equality case shows that $C$ is a disk.

We parametrize the outer boundary of each $G_j$ counterclockwise
and at constant speed by $\gamma_j:[0,1]\to\R^2$. Since $L_j\to P(C)$, we may assume
\[
 \gamma_j\to\gamma\ \text{uniformly},\qquad
 \gamma'_j\stackrel{*}{\rightharpoonup}\gamma'\ \text{in }L^\infty,
 \qquad \operatorname{length}(\gamma)\leq P(C).
\]
We have $\operatorname{conv}\gamma([0,1])=C$. Every point of $\partial C$
is extreme, so $\partial C\subset\gamma([0,1])$. If
$x\in\gamma([0,1])\setminus\partial C$, we follow the curve from $x$ until it first
meets $\partial C$. Its image is connected and meets the circle only at the endpoint, so
\[
 P(C)\geq\operatorname{length}(\gamma)\geq\cH^1(\gamma([0,1]))
    \geq P(C)+\dist(x,\partial C)>P(C).
\]
Thus $\gamma([0,1])=\partial C$. Lifting the angular coordinate, we see that a closed path covering the
circle with winding number zero has length at least $2P(C)$. Since
$\operatorname{length}(\gamma)=P(C)$, the path traverses the circle once in one
direction, possibly with pauses.

Let $U_j$ be the region enclosed by the outer boundary of $G_j$.
Green's formula and the convergence above give
\[
 |U_j|=\frac12\int_0^1\det(\gamma_j,\gamma'_j)\,dt
   \longrightarrow \frac12\int_0^1\det(\gamma,\gamma')\,dt
   =\frac{P(C)^2}{4\pi}=\frac{\pi\alpha}{4},
\]
where positivity of the enclosed areas determines the sign. Applying the
isoperimetric inequality to each hole and summing, we obtain
\[
 0\leq |U_j|-|G_j|
   \leq\frac{(P(G_j)-L_j)^2}{4\pi}\longrightarrow0.
\]
Hence $m=\lim_j|G_j|=\pi\alpha/4>m$, a contradiction.
\end{proof}

\section{Separated drops and the perimeter--capacity diagram}\label{sec:diagram}

For two conductors interacting through the Coulomb kernel $|x-y|^{-1}$
in $\R^3$, Maccarrone and Paffuti \cite{MP} obtained large-distance
expansions of the potential and capacitance coefficients. For
$d\geq2$, we compute the first correction to the energy of $N$ conductors
in $\R^d$ with kernel $|x-y|^{1-d}$.

\begin{proposition}\label{prop:interaction}
Let $K_1,\ldots,K_N\subset\R^d$ be fixed compact sets,
$c_i=\Capa(K_i)>0$, $S=\sum_i c_i$, and let $z_1,\ldots,z_N\in\R^d$
be distinct. Then, as $L\to\infty$,
\begin{equation}\label{eq:far-field}
 I_{d-1}\Bigl(\bigcup_i(K_i+Lz_i)\Bigr)=\frac1S+
 \frac{1}{L^{d-1}S^2}\sum_{i\ne j}
   \frac{c_i c_j}{|z_i-z_j|^{d-1}}+O(L^{-d}).
\end{equation}
The implicit constant may depend on the sets and the centers.
\end{proposition}

\begin{proof}
We apply the mean value theorem to obtain, uniformly for $x\in K_i$,
$y\in K_j$ and $i\ne j$,
\[
 |L(z_i-z_j)+x-y|^{1-d}
 =L^{1-d}|z_i-z_j|^{1-d}+O(L^{-d}).
\]
We set $a=(c_i/S)_{i=1}^N$. For fixed component charges $w_i$, the minimum total
self-energy is $\sum_i w_i^2/c_i$. Applying \eqref{eq:charge-squares}
and the uniform expansion, we obtain
\[
 I_{d-1}\Bigl(\bigcup_i(K_i+Lz_i)\Bigr)=\frac1S+
 \min_{\substack{w_i\geq0\\\sum_iw_i=1}}
 \left\{\sum_i\frac{(w_i-a_i)^2}{c_i}
 +L^{1-d}\sum_{i\ne j}\frac{w_iw_j}{|z_i-z_j|^{d-1}}\right\}
 +O(L^{-d}).
\]
The double sum is Lipschitz on the simplex. To bound the minimum from below, we replace $w$ by $a$ in
the double sum and use
\[
 \sum_i\frac{(w_i-a_i)^2}{c_i}-CL^{1-d}|w-a|
 \geq\frac{|w-a|^2}{\max_i c_i}-CL^{1-d}|w-a|
 \geq-\frac{C^2}{4}\max_i c_i\, L^{2-2d}.
\]
For the upper bound we take $w=a$. Since $2-2d\leq-d$, we obtain
\eqref{eq:far-field}.
\end{proof}

For the supercritical separating balls in Theorem~\ref{thm:phase}
the first correction is positive, since $N\geq2$ and $c_i>0$.
We use the formulation of Goldman, Novaga, and Ruffini for $d\geq2$
\cite[Definition~2.2 and formula~(2.11)]{GNR2} to minimize over
the component charges when their mutual interaction vanishes.

\begin{corollary}\label{cor:profiles}
Let $d\geq2$ and $\alpha>\alpha_0$. For a finite or countable admissible family
with $|E_i|>0$, $\sum_i|E_i|=m$, $w_i\geq0$, and $\sum_iw_i=1$, we have
\[
 \sum_i P(E_i)+\alpha\sum_i w_i^2 I_{d-1}(E_i)
 \geq d\omega_d\sqrt{\frac{2\alpha}{\omega_{d-1}}}.
\]
Equality holds precisely for balls of radii $r_i>0$, with our choice
of representatives, satisfying
\[
 \sum_i r_i^d=R^d,\qquad
 \sum_i r_i^{d-1}=\sqrt{\frac{\alpha}{2\omega_{d-1}}},\qquad
 w_i=\frac{r_i^{d-1}}{\sum_jr_j^{d-1}}.
\]
\end{corollary}

\begin{proof}
We may assume $p=\sum_i P(E_i)<\infty$. By Cauchy--Schwarz and
\eqref{eq:product}, we obtain
\[
 p+\alpha\sum_iw_i^2 I_{d-1}(E_i)
 \geq p+\frac{\alpha}{\sum_i\Capa(E_i)}
 \geq p+\frac{\alpha(d\omega_d)^2}{2\omega_{d-1}p}
 \geq d\omega_d\sqrt{\frac{2\alpha}{\omega_{d-1}}}.
\]
Equality requires $p=d\omega_d\sqrt{\alpha/(2\omega_{d-1})}$,
$w_i=\Capa(E_i)/\sum_j\Capa(E_j)$, and equality in
\eqref{eq:product} for every $E_i$. By Proposition~\ref{prop:product},
these equalities hold precisely for the balls and charges in the statement.
\end{proof}

We now determine which pairs of perimeter and capacity occur at fixed
volume.

\begin{corollary}\label{cor:diagram}
For $d\geq2$ and $m=|B_R|$, we have
\begin{equation}\label{eq:diagram}
 \left\{\left(\frac{P(E)}{P(B_R)},\frac{\Capa(E)}{\Capa(B_R)}\right):
           E\in\mathcal A_m\right\}
 =\{(1,1)\}\ \cup\ \{(x,y):1<y<x\}.
\end{equation}
Every pair with $1<y<x$ is attained by a finite union of disjoint
closed balls.
\end{corollary}

For the lower bound in \eqref{eq:diagram}, we use the Riesz
isocapacitary inequality
\begin{equation}\label{eq:iso-cap}
 |E|=|B_R|\quad\Longrightarrow\quad
 \Capa(E)\geq\Capa(B_R).
\end{equation}
Equality implies $|E\mathbin{\triangle}(x+B_R)|=0$ for some $x\in\R^d$.
For $d=2$, this is the disk inequality for the Newtonian capacity
of the plate $E\times\{0\}\subset\R^3$ studied by P\'olya and Szeg\H{o}
\cite{PS45}, \cite[Section~VII.7.3]{PS51}.
For $d\geq2$, Watanabe's inequality \cite{Watanabe} for the order-one
symmetric stable process gives \eqref{eq:iso-cap}. In the same
dimensions, Betsakos \cite{Betsakos} and M\'endez-Hern\'andez \cite{Mendez}
proved the inequality by symmetrization and rearrangement, respectively.
For $d\geq2$ and $|E|=|B_R|>0$, Cinti, Ognibene, and Ruffini
\cite[Theorem~1.1]{COR} proved, at Sobolev order $1/2$, the quantitative inequality
\[
 \frac{\Capa(E)}{\Capa(B_R)}-1
 \geq c_d\left(\inf_{a\in\R^d}
           \frac{|E\mathbin{\triangle}(a+B_R)|}{|E|}\right)^6
 \qquad(c_d>0).
\]
The dimensional factor between the two capacities cancels in the ratio,
as follows from the duality formula in $\R^d$ \cite[formula~(2.9)]{GNR2}.

For $d\geq2$, we obtain the upper boundary in \eqref{eq:diagram} by
combining Mattila's projection bound \cite[Theorem~3.2]{Mattila90} for
$(d-1)$-planes with the directional perimeter bound. The equality case follows from Proposition~\ref{prop:product}. In $\R^d$, $d\geq2$, Novaga and Ruffini
\cite[Corollary~3.2]{NR} showed that balls maximize order-one capacity
among convex bodies of fixed mean width. For $d=2$ the mean width is
$P(E)/\pi$. For $d\geq1$ and $d-1\leq s<d$, Clark and Laugesen
\cite[Corollary~5]{CL} proved that the closed ball uniquely maximizes capacity, up to
translation, among compact sets of fixed positive mean width.
They take logarithmic capacity in the endpoint case $(d,s)=(1,0)$.
For $d\geq3$, the mean width does not determine the surface area.
Ftouhi and Lamboley \cite[Theorems~1.1--1.2]{FL} determined the diagram
relating volume, perimeter, and the first Dirichlet eigenvalue of smooth bounded
open sets in $\R^d$, $d\geq2$, and described the boundary of the diagram for convex
domains in $d=2$.

\begin{proof}[Proof of Corollary~\ref{cor:diagram}]
For $d\geq2$, the ball gives $(1,1)$. By \eqref{eq:product},
\eqref{eq:iso-cap}, and their equality cases, whenever $K\in\mathcal A_m$ is not a translate of $B_R$, we have
$1<\Capa(K)/\Capa(B_R)<P(K)/P(B_R)$.

We fix $1<y<x$ and take $N=k^d$, $k\in\mathbb N$, with
$(N+1)^{1/d}>x$. On the interval $0\leq s\leq R/(N+1)^{1/d}$, the continuous function
\[
 s\longmapsto (R^d-Ns^d)^{(d-1)/d}+Ns^{d-1}
\]
has endpoint values $R^{d-1}$ and $(N+1)^{1/d}R^{d-1}$. By the intermediate value theorem we may choose $s>0$ and $r=(R^d-Ns^d)^{1/d}$ such that
\[
 r^d+Ns^d=R^d,\qquad r^{d-1}+Ns^{d-1}=xR^{d-1},\qquad
 s\le R(x/N)^{1/(d-1)}.
\]
Hence $Ns^d\to0$, $r\to R$, and $ks=O(N^{-1/[d(d-1)]})\to0$ as $k\to\infty$.

With $e_1=(1,0,\ldots,0)$, we set
\[
 z_j=(r+3s)e_1+3sj\quad (j\in\{0,\ldots,k-1\}^d),\qquad
 K_L=B_r(0)\cup\bigcup_j B_s(Lz_j)\quad(L\ge1).
\]
The balls are pairwise disjoint, so $|K_L|=m$ and $P(K_L)=xP(B_R)$.
By $K_1\subset B_{r+(4+3\sqrt d\,k)s}(0)$ and monotonicity of capacity,
\[
 \frac{\Capa(K_1)}{\Capa(B_R)}
 \le\left(\frac{r+(4+3\sqrt d\,k)s}{R}\right)^{d-1}\longrightarrow1
 \qquad(k\to\infty).
\]
We now fix $k$ with $\Capa(K_1)<y\Capa(B_R)$. As the balls separate,
Lemma~\ref{lem:separated} and homogeneity give
\[
 \lim_{L\to\infty}\frac{\Capa(K_L)}{\Capa(B_R)}
 =\frac{r^{d-1}+Ns^{d-1}}{R^{d-1}}=x>y .
\]

For $L_0\ge1$, we map each ball of $K_{L_0}$ onto its counterpart
in $K_L$ by translation. We denote the resulting map by $T_L$. It fixes
$B_r(0)$ pointwise and preserves distances within each ball. For points
in distinct balls, the distance changes by at most $2|L-L_0|\max_j|z_j|$. Since the balls of
$K_{L_0}$ have positive separation,
\[
 \sup_{\substack{a,b\in K_{L_0}\\a\ne b}}
 \left|\frac{|T_L(a)-T_L(b)|}{|a-b|}-1\right|\longrightarrow0
 \qquad(L\to L_0).
\]
We transport the equilibrium measures by $T_L$ and $T_L^{-1}$ to obtain
$\Capa(K_L)\to\Capa(K_{L_0})$. The intermediate value theorem now gives $\Capa(K_L)=y\Capa(B_R)$ for some $L\ge1$.
\end{proof}

For $d=2$ and $\alpha>4m/\pi$, Muratov, Novaga, and Ruffini
\cite[discussion following Theorem~2.5]{MNR} found that the fraction
$\sqrt{4m/(\pi\alpha)}$ of the charge remains on the disk whose area tends to $m$ in their construction. For a
prescribed planar limit set, they computed the $L^1$ relaxation
\cite[Theorem~1 and Proposition~17]{MNR22}. For $d\geq2$, we construct a minimizing sequence and determine the
limiting fraction of its charge on the central ball.

\begin{corollary}\label{cor:charge-loss}
For $d\geq2$ and $\alpha>\alpha_0$ there is a minimizing sequence $E_k$ with
$|E_k\mathbin{\triangle}B_R|\to0$. If $\mu_k$ is its equilibrium charge,
then for every fixed $M>R$,
\[
 \lim_{k\to\infty}\mu_k(B_M)
      =\sqrt{\frac{\alpha_0}{\alpha}} .
\]
\end{corollary}

\begin{proof}
We take $x=\sqrt{\alpha/\alpha_0}>1$. For each sufficiently large $k$,
Lemma~\ref{lem:separated} allows us to choose $L$ so that $E_k=K_L$ and
its equilibrium charge $\mu_k$ satisfy
\[
 (E_k\setminus B_r)\cap B_k=\varnothing,\qquad
 \left|I_{d-1}(E_k)-\frac{I_{d-1}(B_R)}{x}\right|<\frac1k,\qquad
 \left|\mu_k(B_r)-\frac{r^{d-1}}{xR^{d-1}}\right|<\frac1k .
\]
Since $P(E_k)=xP(B_R)$ and $Ns^d\to0$, we obtain
\[
 \mathcal F_\alpha(E_k)\to xP(B_R)+\frac{\alpha}{x}I_{d-1}(B_R)
    =d\omega_d\sqrt{\frac{2\alpha}{\omega_{d-1}}},
 \qquad |E_k\mathbin{\triangle}B_R|\le2\omega_dNs^d\to0.
\]
We identify the limiting energy with the infimum by Theorem~\ref{thm:phase}
for
$d\geq3$ and by Muratov, Novaga, and Ruffini \cite[Theorem~2.5]{MNR}
for $d=2$. For fixed $M>R$ and $k>M$, we have $\mu_k(B_M)=\mu_k(B_r)$.
Since $r\to R$, we conclude that
$\lim_{k\to\infty}\mu_k(B_M)=1/x=\sqrt{\alpha_0/\alpha}$.
\end{proof}

\section*{Acknowledgement}
We used AI assistance in developing and checking some of the mathematical arguments.

\end{document}